\documentclass[reqno,a4paper,11pt]{amsart} \usepackage{amssymb,amsmath,amscd,amsfonts} \usepackage{stmaryrd} \usepackage{mathtools} \usepackage[english]{babel} \usepackage{xcolor} \usepackage{hyperref} 

\numberwithin{equation}{section} 
\newtheorem{theorem}{Theorem}[section] \newtheorem{proposition}[theorem]{Proposition}  \newtheorem{lemma}[theorem]{Lemma} \theoremstyle{definition} 
 \newtheorem{example}[theorem]{Example} \theoremstyle{remark} 
\newtheorem{remark}[theorem]{Remark}

\makeatletter
\newcommand{\Cz}{%
  \@ifnextchar\bgroup{\Cz@with}{\Cz@no}%
}
\newcommand{\Cz@with}[1]{%
  \def\tempa{#1}%
  \def\tempb{1}%
  \ifx\tempa\tempb
    z\mathbb{C}\llbracket z\rrbracket%
  \else
    z^{#1}\mathbb{C}\llbracket z\rrbracket%
  \fi
}
\newcommand{\Cz@no}{%
  \mathbb{C}\llbracket z\rrbracket%
}
\makeatother

\newcommand{\Nn}{\mathbb{N}}
\newcommand{\Rr}{\mathbb{R}}
\newcommand{\Qq}{\mathbb{Q}}
\newcommand{\Cc}{\mathbb{C}}
\newcommand{\Zz}{\mathbb{Z}}
\newcommand{\A}{\mathcal{A}}
\newcommand{\CM}{\mathcal{C}}
\newcommand{\Pp}{\mathbb{P}}

\newcommand{\HH}{\mathcal{H}}
\newcommand{\ord}{\operatorname{ord}}
\newcommand{\dist}[1]{\|#1\|_{\Zz}}

\begin{document}
\title[Siegel--Brjuno theorem in ultradifferentiable classes]{A KAM--type proof of the Siegel--Brjuno linearization theorem in ultradifferentiable classes}


\date{\today}

\author[Gaiv\~ao]{Jos\'e Pedro Gaiv\~ao}
\thanks{J. P. Gaiv\~ao was funded by national funds through FCT—Fundação para a Ciência e a
Tecnologia, I.P., in the framework of the unit UID/06522/2025. T. Morgadinho was supported by a research scholarship from the Calouste Gulbenkian Foundation (Fundação Calouste Gulbenkian) [under the program "New Talents in Mathematics" / Grant No. 329081].}
\address{Universidade de Lisboa\\
ISEG Lisbon School of Economics \& Management, ISEG Research\\
Rua do Quelhas 6, 1200-781 Lisboa, Portugal}
\email{jpgaivao@iseg.ulisboa.pt}

\author[Morgadinho]{Tiago Morgadinho}
\address{Rua do Quelhas 6, 1200-781 Lisboa}
\email{tiagomorgadinho45@gmail.com}

\begin{abstract}
We revisit Siegel's center problem for germs of diffeomorphisms in one variable in the ultradifferentiable class $\CM(M)$ associated with a weight sequence $M=(M_n)$. Carletti and Marmi proved that if $\alpha$ is a Brjuno number, then every germ $f(z)=e^{2\pi i\alpha}z+O(z^2)$ in $\CM(M)$ is linearizable by a change of coordinates in the same class. Their proof used the majorant series method and Davie's lemma. In this note, we give a short, self-contained KAM-type proof of this result. It also yields the sharp coefficient in front of the Brjuno function in the estimate for the linearization radius, both in the analytic and ultradifferentiable cases. Earlier KAM-type proofs of the analytic Siegel--Brjuno theorem did not reach the sharp coefficient. Following a recent approach to the linearization of analytic vector fields on the torus, our proof proceeds inductively, eliminating coefficients (large divisors) according to the arithmetic properties of the convergents of $\alpha$. The resulting loss of radius produces exactly the Brjuno sum. The argument uses logarithmic convexity of $M$ only and does not require differentiating a germ in a weighted norm.
\end{abstract}

\maketitle

\begingroup
\let\clearpage\relax
\tableofcontents
\endgroup

\section{Introduction}

Let $f(z)=\lambda z+O(z^2)$ be a formal power series with $\lambda\in\Cc^*$. The Siegel's center linearization problem asks for a formal power series $h(z)=z+O(z^2)$ such that
\begin{equation}\label{eq:linearization}
f\circ h=h\circ R_\lambda,\qquad R_\lambda(z):=\lambda z,
\end{equation}
and, if $f$ belongs to some regularity class, whether $h$ belongs to the same class. If $\lambda$ is not a root of unity, \eqref{eq:linearization} has a unique formal solution with $h'(0)=1$. In the analytic category, the hyperbolic case $|\lambda|\ne1$ goes back to Koenigs \cite{koenigs1884}. In the elliptic case $\lambda=e^{2\pi i\alpha}$, $\alpha\in\Rr\setminus\Qq$, Siegel \cite{siegel1942} proved convergence for Diophantine numbers $\alpha$, and Brjuno \cite{brjuno1971} extended this to the so-called Brjuno numbers,
$$
B(\alpha):=\sum_{n\ge0}\frac{\log q_{n+1}}{q_n}<\infty,
$$
where $p_n/q_n$ are the convergents of $\alpha$. Yoccoz \cite{AST_1995__231__1_0} proved that the Brjuno condition is also necessary.

Carletti and Marmi \cite{CarlettiMarmi2000} studied the same problem in ultradifferentiable classes. Given a sequence $M=(M_n)_{n\ge1}$ of positive numbers, let $\CM(M)$ be the set of formal power series $f=\sum_{n\ge0}f_nz^n$ for which there are $a,b>0$ with $|f_n|\le ab^nM_n$ for all $n\ge1$. The analytic class corresponds to $M_n=1$ and the Gevrey-$s$ class to $M_n=(n!)^s$. They further impose the following conditions on $M$:
\begin{enumerate}
\item[(M0)] $\inf_{n\ge1}M_n^{1/n}>0$;
\item[(M1)] there is $C_1>0$ such that $M_{n+1}\le C_1^{\,n+1}M_n$ for all $n\ge1$;
\item[(M2)] $(M_n)_{n\ge1}$ is logarithmically convex: $M_n^2\le M_{n-1}M_{n+1}$ for $n\ge2$;
\item[(M3)] $M_nM_m\le M_{n+m-1}$ for all $n,m\ge1$.
\end{enumerate}
Under these conditions, it is known that $\CM(M)$ is an algebra that is closed under differentiation, composition and inversion (see Proposition~\ref{prop:closure}). As we shall see, for the linearization theorem we show that only the logarithmic convexity (M2) matters: (M0) and (M3) follow from (M2) up to a harmless normalization, and (M1) is needed only for closure under differentiation (Remark~\ref{rmk:CM03}), which will not be used in our arguments.

Our main result is the following.

\begin{theorem}\label{thm:main}
Let $M=(M_n)_{n\ge1}$ be a positive, logarithmically convex sequence, let $\lambda=e^{2\pi i\alpha}$ with $\alpha$ a Brjuno number, and let $f=\lambda z+F(z)$ with $F\in\Cz{2}\cap\CM(M)$. Then, the unique formal solution $h$ of \eqref{eq:linearization} with $h(z)=z+O(z^2)$ satisfies $h\in\CM(M)$ and $h^{-1}\in\CM(M)$.
More precisely, let $\|\cdot\|_\rho$ be the norm \eqref{eq:norm} associated with $M$,  $\rho_0>0$ with $\|F\|_{\rho_0}<\infty$, and set
$$
\beta:=\log(32e)+\log^+\frac{\|F\|_{\rho_0}}{\rho_0},\qquad S(\alpha)\footnote{The denominators $q_n$, with $n\geq1$, are bounded from below by the Fibonacci numbers, hence $S(\alpha)<5$ (see Section~\ref{sec:arithmetic}).}:=\sum_{n\ge0}\frac1{q_n}.
$$
Then $\|h\|_{\rho}<\infty$ for $\rho=\frac{\rho_0}{2}\,e^{-B(\alpha)-\beta S(\alpha)}$. In the analytic case $M_n=1$, $\rho$ is a lower bound for the radius of convergence of $h$.
\end{theorem}

The theorem itself is due to Carletti and Marmi \cite[Theorem~2.3(1)]{CarlettiMarmi2000}, who proved it by a direct majorant-series argument combined with an arithmetical lemma due to Davie. In the analytic case, Yoccoz \cite{AST_1995__231__1_0} showed, using renormalization, that the radius of convergence $\rho_h$ of the linearization of any germ univalent in the unit disk satisfies $\log \rho_h\ge -B(\alpha)-C$, with $C>0$ independent of $\alpha$, and that this lower bound is optimal. Brjuno's original argument yields a coefficient $2$ in front of $B(\alpha)$, and Yoccoz asked whether a direct analysis of the power series of $h$ could recover the sharp coefficient. Carletti and Marmi obtained it, in the ultradifferentiable setting as well, by manipulating the power series expansion of $h$ directly.
The purpose of this paper is to give yet another proof of the same bound, in the spirit of KAM theory: an inductive scheme in which the arithmetic nature of the problem is visible at every step. 

The strategy of the proof of Theorem~\ref{thm:main} is the following. Writing $h=I+H$, equation~\eqref{eq:linearization} becomes $$L_\lambda H := H\circ R_\lambda-\lambda H=F\circ(I+H),$$ and the coefficient of $z^m$ on the left-hand side is $\lambda(\lambda^{m-1}-1)H_m$. Because $\liminf_m|\lambda^{m-1}-1|=0$, the diagonal operator $L_\lambda$ has an unbounded inverse and solving the equation in one step through a Banach fixed point argument is not possible. Instead, we eliminate the monomials of $L_\lambda H- F\circ(I+H)$ step-by-step in a controlled way using the continued fraction expansion of $\alpha$. At step $n$ we eliminate an infinite number of monomials $z^m$ called \textit{large divisors}, i.e., $|\lambda^{m-1}-1|>\sigma_n:=2| q_{n-1}\alpha-p_{n-1}|$. For these monomials, the corresponding inverse diagonal coefficients of $L_\lambda$ have modulus at most $1/\sigma_n<q_n$. 
Moreover, the best approximation property implies that every monomial of degree $m\le q_n$ is a large divisor (Lemma~\ref{lemma:arithmetic}). Consequently, after eliminating the large divisors at step $n$, the remainder has order at least $q_n+1$ (see Proposition~\ref{prop:induction}).
At the next step, shrinking the radius by a factor $e^{-x}$ reduces the norm of this remainder by a factor $e^{-x(q_n+1)}$. On the other hand, inverting the diagonal coefficients associated with the next set of large divisors involves a factor bounded by $q_{n+1}$. Balancing these two effects leads to the natural choice $x\approx\log q_{n+1}/q_n$. Summing the successive losses of radius gives precisely the Brjuno sum $B(\alpha)$.


All the estimates in the proof follow from the sub-multiplicativity of the norm $\|\cdot\|_\rho$ (see Lemma~\ref{lemma:product}).
This is a consequence of logarithmic convexity. 
For a general class, differentiation may shrink the domain of a germ by a fixed factor (Example~\ref{ex:fast}). This would be fatal for an infinite iteration. We never estimate $\partial f$ in a weighted norm. Where the classical proof uses $\|\partial f\|$, we use instead the derivative of the function $\rho\mapsto\|f\|_\rho$, which obeys the analytic Cauchy estimate with no loss (Lemmas~\ref{lemma:lagrange} and~\ref{lemma:cauchy}). As a result the estimates, and the constants, are literally the same for every class, including the analytic one. Therefore, among the conditions on $M$ that define the ultradifferentiable class $\CM(M)$, the proof of Theorem~\ref{thm:main} uses only (M2).

The inductive scheme we use is an adaptation of the one used in \cite{arxiv260725610}, developed for the linearization of analytic vector fields on the torus. KAM-type approaches to the Siegel's center problem are not new: an iterative (Newton-type) scheme already appears in Brjuno's work \cite[\S4]{brjuno1971}, and a short, pedagogical and self-contained proof of Siegel--Brjuno theorem in the analytic class was recently given by Bernard \cite{bernard}. As it is usual in KAM, the truncation orders are dyadic $2^k$, and the resulting estimate obtained in \cite{bernard} (already obtained by Brjuno) is $\rho\gtrsim e^{-2b(\lambda)}$, where $b(\lambda)=\sum_{k\ge1}2^{-k}\log\Omega_{2^k}^{-1}$ and $\Omega_n=\min_{1\le\ell\le n}|\lambda^\ell-1|$. Since $2b(\lambda)$ is bounded below by $2B(\alpha)$ up to adding a constant independent of $\alpha$, the coefficient in front of the Brjuno function is at least $2$. The point of the present scheme is to let the optimal truncation orders be determined by the denominators of the convergents of the continued fraction expansion of $\alpha$, rather than by powers of $2$.
As far as we are aware, this gives the first KAM-type proof of the Siegel--Brjuno theorem with the sharp coefficient $1$ in front of $B(\alpha)$, both in the analytic class and in the ultradifferentiable classes $\CM(M)$.

The rest of the paper is organized as follows: \S\ref{sec:formal} collects the formal power series facts we need, \S\ref{sec:classes} recalls the basic properties of the ultradifferentiable classes we use, \S\ref{sec:linearization} treats the hyperbolic case and the elimination step in the elliptic case, \S\ref{sec:arithmetic} contains the arithmetic and the inductive scheme, and \S\ref{sec:convergence} proves Theorem~\ref{thm:main}.

\section{Formal power series}\label{sec:formal}

Let $\Cz$ be the ring of formal power series $f=\sum_{n\ge0}f_nz^n$ with complex coefficients, and let $\ord(f)=\min\{n\geq0:f_n\ne0\}$, with $\ord(0)=\infty$. For $k\ge1$, let $\Cz{k}=\{f\in \Cz:\ord(f)\ge k\}$. For $g\in\Cz{1}$, the composition $f\circ g=\sum_kf_kg^k$ is well defined, because $\ord(g^k)\ge k$. We write $I(z)=z$.

\begin{lemma}\label{lemma:difference}
Let $\phi\in\Cz$ and $a,t\in\Cz{1}$. Then
$$
\phi\circ(a+t)-\phi\circ a=t\cdot\sum_{k\ge1}\phi_k\sum_{i+j=k-1}(a+t)^ia^j.
$$
In particular $\ord(\phi\circ(a+t)-\phi\circ a)\ge\ord(t)$, and $\ord(\phi\circ(a+t)-\phi\circ a)\ge\ord(t)+1$ if $\phi\in\Cz{2}$.
\end{lemma}
\begin{proof}
The identity follows from $(a+t)^k-a^k=t\sum_{i+j=k-1}(a+t)^ia^j$. If $\phi\in\Cz{2}$, only the terms with $k\ge2$ contribute, and then $i+j\ge1$, so the second factor lies in $\Cz{1}$.
\end{proof}

\begin{lemma}\label{lemma:formal inverse}
Let $f=\lambda I+F$ with $\lambda\ne0$ and $F\in\Cz{2}$. There is a unique $g\in\Cz{1}$ with $f\circ g=g\circ f=I$. It has the form $g=\lambda^{-1}I+G$ with $G\in\Cz{2}$.
\end{lemma}
\begin{proof}
Write $g=\mu I+G$ with $\mu=\lambda^{-1}$. Then $f\circ g=I+\lambda G+F\circ(\mu I+G)$, so $f\circ g=I$ means $\lambda G_m=-(F\circ(\mu I+G))_m$ for $m\ge2$. Because $F\in\Cz{2}$, the right-hand side involves only $G_2,\dots,G_{m-1}$. These equations therefore determine $G$ recursively, and uniquely. The same argument applied to $g$ gives $\tilde f$ with $g\circ\tilde f=I$, and then $f=f\circ(g\circ\tilde f)=(f\circ g)\circ\tilde f=\tilde f$.
\end{proof}

\section{Ultradifferentiable classes}\label{sec:classes}

In this section we recall some basic facts about the ultradifferentiable classes considered in \cite{CarlettiMarmi2000}. These classes provide a natural framework interpolating between the smooth and analytic settings and have attracted considerable attention in recent years, particularly in connection with KAM theory and small-divisor problems; see, for instance, \cite{Bounemoura_Fejoz_2021, Poschel_2021} and the references therein.

\subsection{Normalization of the weight}

The class $\CM(M)$ does not change if $M_n$ is replaced by $\kappa\tau^nM_n$ with $\kappa,\tau>0$. We use this freedom to pass to a weight with more convenient properties.

\begin{lemma}\label{lemma:normalization}
Let $M=(M_n)_{n\ge1}$ satisfy \textup{(M2)}. Define $w_0:=1$ and
$$
w_n:=\frac{M_n}{M_1}\Big(\frac{M_1}{M_2}\Big)^{n-1}\qquad(n\ge1).
$$
Then:
\begin{enumerate}
\item[(a)] $w_n=\kappa\tau^nM_n$ for $n\ge1$, with $\kappa=M_2/M_1^2$ and $\tau=M_1/M_2$; hence $\CM(M)=\CM(w)$;
\item[(b)] $w_0=w_1=w_2=1$, and $w_n^2\le w_{n-1}w_{n+1}$ for every $n\ge1$;
\item[(c)] if $M$ also satisfies \textup{(M1)}, then $w_{n+1}\le C^{n+1}w_n$ for all $n\ge0$, where $C:=\max\{1,C_1\}\max\{1,M_1/M_2\}$.
\end{enumerate}
\end{lemma}
\begin{proof}
(a) is a direct computation. For (b), the values $w_1=w_2=1$ are immediate. For $n\ge2$ the factors $\kappa\tau^n$ cancel in $w_n^2\le w_{n-1}w_{n+1}$, which is therefore (M2). For $n=1$ the inequality trivially holds. Finally, regarding (c), if $n\ge1$, then $w_{n+1}/w_n=(M_{n+1}/M_n)(M_1/M_2)\le C_1^{n+1}M_1/M_2\le C^{n+1}$; if $n=0$, then $w_1/w_0=1\le C$.
\end{proof}

\begin{remark}\label{rmk:CM03}
Conditions (M0) and (M3) are not used below. In fact both are essentially consequences of (M2). If $M$ is logarithmically convex, then $M_{k+1}/M_k\ge M_2/M_1$ for all $k$, hence $M_n\ge M_1(M_2/M_1)^{n-1}$, and (M0) follows. Moreover, the majorization inequality \eqref{eq:majorization} below, applied to the convex sequence $k\mapsto\log M_{k+1}$ ($k\ge0$) with $a=\min(n,m)-1$, $b=\max(n,m)-1$ and $d=a$, gives $M_nM_m\le M_1M_{n+m-1}$ for all $n,m\ge1$. So, given (M2), condition (M3) is equivalent to the normalization $M_1\le1$; the case $n=m=1$ of (M3) shows that this normalization is necessary. Condition (M1) is used only for closure under differentiation (Proposition~\ref{prop:closure}(d)).
\end{remark}

\begin{lemma}\label{lemma:logconvex}
Let $(w_n)_{n\ge0}$ be positive, with $w_0=w_1=1$ and $w_n^2\le w_{n-1}w_{n+1}$ for $n\ge1$. Then:
\begin{enumerate}
\item[(a)] $(w_n)$ is non-decreasing, so $w_n\ge1$;
\item[(b)] $w_iw_j\le w_{i+j}$ for all $i,j\ge0$;
\item[(c)] $w_iw_j\le w_{i+j-1}$ for all $i,j\ge1$;
\item[(d)] $w_kw_{n_1}\cdots w_{n_k}\le w_{n_1+\cdots+n_k}$ for all $k\ge1$ and $n_1,\dots,n_k\ge1$.
\end{enumerate}
\end{lemma}
\begin{proof}
Let $\ell_n=\log w_n$ and $\Delta_n=\ell_{n+1}-\ell_n$. By hypothesis $(\Delta_n)_{n\ge0}$ is non-decreasing, and $\Delta_0=0$. Hence $\Delta_n\ge0$, which is (a). Now let $0\le d\le a\le b$ be integers. The following argument uses only that $(\Delta_n)$ is non-decreasing, so \eqref{eq:majorization} holds for every convex sequence $(\ell_n)_{n\ge0}$. Pairing the terms of two sums of $d$ terms each gives
$$
\ell_{b+d}-\ell_b=\sum_{i=0}^{d-1}\Delta_{b+i}\ \ge\ \sum_{i=0}^{d-1}\Delta_{a-d+i}=\ell_a-\ell_{a-d},
$$
that is,
\begin{equation}\label{eq:majorization}
\ell_a+\ell_b\le\ell_{a-d}+\ell_{b+d}.
\end{equation}
With $a=\min(i,j)$, $b=\max(i,j)$ and $d=a$, \eqref{eq:majorization} gives (b), since $\ell_0=0$. With $d=a-1$ (for $i,j\ge1$) it gives (c), since $\ell_1=0$. Applying (c) $k-1$ times gives $w_{n_1}\cdots w_{n_k}\le w_{n-k+1}$, where $n=\sum n_i$. One more application of (c), to the indices $k\ge1$ and $n-k+1\ge1$, gives $w_kw_{n-k+1}\le w_n$, which is (d).
\end{proof}

From now on we fix $M$ satisfying (M2) and denote by $w$ its normalization from Lemma~\ref{lemma:normalization}. For $\rho>0$ and $f\in\Cz$ we set
\begin{equation}\label{eq:norm}
\|f\|_\rho:=\sum_{n\ge0}\frac{|f_n|}{w_n}\rho^n\in[0,\infty],
\end{equation}
and 
$$
\A_\rho:=\{f:\|f\|_\rho<\infty\},\qquad \A^{k}_\rho:=\A_\rho\cap\Cz{k}.
$$
The space $\A_\rho$ is a weighted $\ell^1$-space, hence a Banach space, and $\A^k_\rho$ is a closed subspace. The norm $\|f\|_\rho$ is non-decreasing in $\rho$, $\|I\|_\rho=\rho$ and $\|1\|_\rho=1$. Moreover $\CM(M)=\CM(w)=\bigcup_{\rho>0}\A_\rho$: if $|f_n|\le ab^nw_n$, then $\|f\|_\rho<\infty$ for $\rho<1/b$; conversely $|f_n|\le\|f\|_\rho\rho^{-n}w_n$. We use repeatedly that if $u=\sum_ku_k$ with $\ord(u_k)\to\infty$, then $\|u\|_\rho\le\sum_k\|u_k\|_\rho$, because each coefficient of $u$ is a finite sum of coefficients of the $u_k$.

\subsection{The basic estimates}

\begin{lemma}[Products]\label{lemma:product}
For all $k\ge1$ and $h_1,\dots,h_k\in\Cz{1}$,
$$
\|h_1\cdots h_k\|_\rho\le\dfrac{1}{w_k}\|h_1\|_\rho\cdots\|h_k\|_\rho.
$$ 
\end{lemma}
\begin{proof}
The coefficient of $z^n$ in $h_1\cdots h_k$ is a sum of products $(h_1)_{n_1}\cdots(h_k)_{n_k}$ over $n_1+\cdots+n_k=n$. Hence
$$
\|h_1\cdots h_k\|_\rho\le\sum_{n_1,\dots,n_k}\frac{\rho^{n_1+\cdots+n_k}}{w_{n_1+\cdots+n_k}}\prod_i|(h_i)_{n_i}|.
$$
In (b) only indices $n_i\ge1$ occur, and Lemma~\ref{lemma:logconvex}(d) gives $w_{n_1+\cdots+n_k}\ge w_k\prod_iw_{n_i}$. The sum then factorizes into $w_k^{-1}\prod_i\|h_i\|_\rho$. 
\end{proof}

\begin{lemma}[Composition]\label{lemma:composition}
If $g\in\Cz{1}$ and $\|g\|_\rho\le r$, then $\|f\circ g\|_\rho\le\|f\|_r$ for every $f\in\Cz$.
\end{lemma}
\begin{proof}
By Lemma~\ref{lemma:product}, $\|g^k\|_\rho\le r^k/w_k$ for $k\ge1$, and this also holds for $k=0$. Hence $\|f\circ g\|_\rho\le\sum_k|f_k|\,\|g^k\|_\rho\le\sum_k|f_k|r^k/w_k=\|f\|_r$.
\end{proof}

For $f\in\Cz$ and $r>0$ we define the \emph{derivative} norm,
$$
\|f\|'_r:=\sum_{n\ge1}\frac{n|f_n|}{w_n}r^{n-1}\in[0,\infty].
$$
The name comes from the fact that $\|f\|'_r=\frac{d}{dr}\|f\|_r$ whenever $\|f\|_R<\infty$ for some $R>r$. We stress that $\|f\|'_r$ is not the norm of $\partial f$. The following two lemmas are the substitutes, valid in every class, for the classical Lagrange and Cauchy estimates.

\begin{lemma}[Lagrange-type estimate]\label{lemma:lagrange}
Let $g_1,g_2\in\Cz{1}$ with $\|g_1\|_\rho,\|g_2\|_\rho\le r$. Then, for every $f\in\Cz$,
$$
\|f\circ g_1-f\circ g_2\|_\rho\le\|f\|'_r\,\|g_1-g_2\|_\rho.
$$
\end{lemma}
\begin{proof}
We have $f\circ g_1-f\circ g_2=\sum_{k\ge1}f_k(g_1^k-g_2^k)$ and $g_1^k-g_2^k=\sum_{i+j=k-1}(g_1-g_2)g_1^ig_2^j$. Each of these $k$ terms is a product of $k$ factors in $\Cz{1}$. By Lemma~\ref{lemma:product} each has norm at most $\|g_1-g_2\|_\rho\,r^{k-1}/w_k$. Therefore
$$
\|f\circ g_1-f\circ g_2\|_\rho\le\sum_{k\ge1}|f_k|\,\frac{k\,r^{k-1}}{w_k}\,\|g_1-g_2\|_\rho=\|f\|'_r\,\|g_1-g_2\|_\rho. \qedhere
$$
\end{proof}

\begin{lemma}[Cauchy-type estimates]\label{lemma:cauchy}
Let $0<r\le R$ and $f\in\A_R$. Then
\begin{enumerate}
\item[(a)] if $r<R$, then $\|f\|'_r\le\dfrac{\|f\|_R}{R-r}$;
\item[(b)] if $\ord(f)\ge N$, then $\|f\|_r\le(r/R)^N\|f\|_R$.
\end{enumerate}
\end{lemma}
\begin{proof}
Since $R^n-r^n=(R-r)\sum_{i=0}^{n-1}r^iR^{n-1-i}$, we have $(R-r)\,n\,r^{n-1}\le R^n$. Multiplying by $|f_n|/w_n$ and summing gives (a). For (b), $r^n=(r/R)^nR^n\le(r/R)^NR^n$ whenever $n\ge N$.
\end{proof}

In both lemmas the weights cancel. Consequently, every estimate below has exactly the same form, with the same constants, as in the analytic case $w_n\equiv1$.

\begin{lemma}[Inverse]\label{lemma:inverse}
Let $G\in\Cz{2}$ with $\|G\|_\rho\le\varepsilon$ and $\rho>3\varepsilon$. Then $(I+G)^{-1}=I+H$ with $H\in\A^2_{\rho-3\varepsilon}$ and $\|H\|_{\rho-3\varepsilon}\le\varepsilon$.
\end{lemma}
\begin{proof}
Given $H\in \Cz{2}$, define $T(H):=-G\circ(I+H)$, which also belongs to $\Cz{2}$. 
By Lemma~\ref{lemma:formal inverse}, the unique fixed point $H$ of $T$ determines the inverse of $I+G$, i.e., $(I+G)^{-1}=I+H$. It remains to show the norm estimate for $H$. 
Let $s=\rho-3\varepsilon$ and $X=\{H\in\A^2_s:\|H\|_s\le\varepsilon\}$, a complete metric space. It is easy to see that $T$ is a contraction on $X$. Indeed, for $H\in X$ we have $\|I+H\|_s\le s+\varepsilon$, so Lemma~\ref{lemma:composition} gives $\|T(H)\|_s\le\|G\|_{s+\varepsilon}\le\varepsilon$. For $H_1,H_2\in X$, Lemmas~\ref{lemma:lagrange} and~\ref{lemma:cauchy}(a) give
$$
\|T(H_1)-T(H_2)\|_s\le\|G\|'_{s+\varepsilon}\|H_1-H_2\|_s\le\frac{\|G\|_\rho}{\rho-s-\varepsilon}\|H_1-H_2\|_s\le\tfrac12\|H_1-H_2\|_s.
$$
This shows that the unique fixed point $H$ of $T$ belongs to $X$.
\end{proof}

\subsection{Closure properties}

In the following proposition, we gather the basic properties of the spaces $\A_\rho$ and the associated ultradifferentiable class $\CM(M)$.

\begin{proposition}\label{prop:closure}
Let $M$ satisfy \textup{(M2)}.
\begin{enumerate}
\item[(a)] Each $\A_\rho$ is a Banach algebra; hence $\CM(M)$ is an algebra.
\item[(b)] If $f\in\CM(M)$ and $g\in\Cz{1}\cap\CM(M)$, then $f\circ g\in\CM(M)$.
\item[(c)] If $f=\lambda I+F\in\CM(M)$ with $\lambda\ne0$ and $F\in\Cz{2}$, then $f^{-1}\in\CM(M)$.
\item[(d)] If $M$ also satisfies \textup{(M1)}, then $\CM(M)$ is closed under $\partial$. More precisely, $\|\partial f\|_\rho\le C\|f\|'_{C\rho}\le\dfrac{C\|f\|_R}{R-C\rho}$ whenever $C\rho<R$, with $C$ as in Lemma~\ref{lemma:normalization}(c).
\end{enumerate}
\end{proposition}
\begin{proof}
(a) is Lemma~\ref{lemma:product}. For (b), let $f\in\A_r$. Since $g\in\Cz{1}$, $\|g\|_\rho\to0$ as $\rho\to0$, so $\|g\|_\rho\le r$ for small $\rho$, and Lemma~\ref{lemma:composition} applies. For (c), write $f=(\lambda I)\circ(I+\lambda^{-1}F)$. Since $F\in\Cz{2}$, $\|\lambda^{-1}F\|_\rho=O(\rho^2)$, so $\varepsilon:=\|\lambda^{-1}F\|_\rho<\rho/3$ for small $\rho$. By Lemma~\ref{lemma:inverse}, $K:=(I+\lambda^{-1}F)^{-1}\in\CM(M)$. Hence $f^{-1}=K\circ(\lambda^{-1}I)\in\CM(M)$, since $\|K\circ(\lambda^{-1}I)\|_s=\|K\|_{s/|\lambda|}$. For (d), $w_n\le C^nw_{n-1}$, so
$$
\|\partial f\|_\rho=\sum_{n\ge1}\frac{n|f_n|}{w_{n-1}}\rho^{n-1}\le\sum_{n\ge1}\frac{n|f_n|}{w_n}C^n\rho^{n-1}=C\|f\|'_{C\rho},
$$
and Lemma~\ref{lemma:cauchy}(a) finishes the proof.
\end{proof}

\begin{example}\label{ex:fast}
\begin{enumerate}
\item $M_n = 1$ gives the analytic class, $w_n = 1$, and $\|f\|_\rho=\sum|f_n|\rho^n$.
\item $M_n=(n!)^s$ with $s>0$ gives the Gevrey-$s$ class. Conditions (M1) and (M2) are immediate, and (M3) reads $(n!\,m!)^s\le((n+m-1)!)^s$, which holds because  $\binom{n+m-1}{n}\ge\binom{m}{m-1}=m$ for all $n,m\ge 1$.
\item $M_n=q^{n^2-1}$ with $q>1$ satisfies (M0)--(M3); for (M3) note $(n+m-1)^2-1-(n^2-1)-(m^2-1)=2(n-1)(m-1)\ge0$. Here $w_n/w_{n-1}=\tau q^{2n-1}$ (see Lemma~\ref{lemma:normalization}) grows geometrically, and a loss of radius by a \emph{fixed factor} under differentiation is unavoidable: $f_n:=w_nR^{-n}n^{-2}$ defines $f\in\A_R$, but $\|\partial f\|_\rho=\sum_{n\ge1}\tau q^{2n-1}n^{-1}R^{-n}\rho^{n-1}=\infty$ for $\rho>R/q^2$. In the analytic and Gevrey cases, where $w_n/w_{n-1}$ grows at most polynomially, the loss can instead be made arbitrarily small. An iterative proof that differentiated a germ at every step would therefore lose a fixed factor of radius at every step. This is why the proof below never differentiates a germ in a weighted norm.
\end{enumerate}
\end{example}

\section{The linearization problem}\label{sec:linearization}

Let $f=\lambda I+F$ with $\lambda\in\Cc^*$ and $F\in\Cz{2}$. For $g=I+G$ with $G\in\Cz{2}$ we have $f\circ g=\lambda I+\lambda G+F\circ(I+G)$ and $g\circ R_\lambda=\lambda I+G\circ R_\lambda$. Hence \eqref{eq:linearization} is equivalent to
\begin{equation}\label{eq:homological}
L_\lambda G=F\circ(I+G),\qquad (L_\lambda G)_m:=\lambda(\lambda^{m-1}-1)G_m.
\end{equation}

\begin{lemma}[Formal solution]\label{thm:formal}
If $\lambda$ is not a root of unity, \eqref{eq:homological} has a unique solution $G\in\Cz{2}$.
\end{lemma}
\begin{proof}
The coefficient of $z^m$ in $F\circ(I+G)$ involves only $G_j$ with $j<m$, because $F\in\Cz{2}$. Since $\lambda^m\ne\lambda$ for $m\ge2$, equation~\eqref{eq:homological} determines $G_m$ recursively and uniquely.
\end{proof}

\subsection{The hyperbolic case}\label{sec:hyperbolic}

If $|\lambda|\ne1$, then there are no small divisors: for $m\ge2$, $|\lambda^m-\lambda|\ge\kappa:=|\lambda|\,\big|1-|\lambda|\big|>0$, so $\|L_\lambda^{-1}H\|_\rho\le\kappa^{-1}\|H\|_\rho$ for $H\in\Cz{2}$. Let $F\in\CM(M)$ and choose $\rho>0$ with $\|F\|_{3\rho}\le\kappa\rho/2$; this is possible because $\|F\|_{3\rho}=O(\rho^2)$. Then $\|F\|'_{2\rho}\le\|F\|_{3\rho}/\rho\le\kappa/2$ by Lemma~\ref{lemma:cauchy}(a). By Lemmas~\ref{lemma:composition} and~\ref{lemma:lagrange}, the map $G\mapsto L_\lambda^{-1}(F\circ(I+G))$ sends the ball $\{G\in\A^2_\rho:\|G\|_\rho\le\rho\}$ into itself and is a contraction with constant $1/2$. Its fixed point solves~\eqref{eq:homological}. Hence, for $|\lambda|\ne1$, the linearization of any $f\in\CM(M)$ lies in $\CM(M)$, with no arithmetic condition.

\subsection{Elimination of large divisors}\label{sec:one-step}

From now on $|\lambda|=1$ and $\lambda$ is not a root of unity. For $\sigma>0$ let
$$
\Nn^+_\sigma:=\{q\ge1:|\lambda^q-1|\le\sigma\},\qquad \Nn^-_\sigma:=\Nn\setminus\Nn^+_\sigma.
$$
The monomial $z^m$ ($m\ge2$) is called a \emph{large divisor} if $m-1\in\Nn^-_\sigma$. For $H\in\Cz{2}$ let $\Pp^\pm_\sigma H:=\sum_{m\ge2,\ m-1\in\Nn^\pm_\sigma}H_mz^m$, and let $$\Lambda_\sigma H:=\sum_{m\ge2,\ m-1\in\Nn^-_\sigma}(\lambda^m-\lambda)^{-1}H_mz^m.$$ Then $L_\lambda\Lambda_\sigma=\Pp^-_\sigma$. Since $|\lambda^m-\lambda|=|\lambda^{m-1}-1|>\sigma$ for large divisors,
\begin{equation}\label{eq:Lambda}
\|\Pp^\pm_\sigma H\|_\rho\le\|H\|_\rho,\qquad\|\Lambda_\sigma H\|_\rho\le\sigma^{-1}\|H\|_\rho.
\end{equation}

The following proposition allows to eliminate large divisors. 
\begin{proposition}[Elimination of large divisors]\label{prop:one-step}
Let $0<\sigma\le2$, $\varepsilon>0$, $R>7\varepsilon$, and let $F\in\Cz{2}$ satisfy
\begin{equation}\label{eq:one-step hyp}
\|F\|_{R+\varepsilon}\le\frac{\sigma\varepsilon}{2}.
\end{equation}
Then there is a unique $G\in\A^2_{R-\varepsilon}$ with $\|G\|_{R-\varepsilon}\le\varepsilon$ and
$$
L_\lambda G=\Pp^-_\sigma\big(F\circ(I+G)\big).
$$
Moreover, with $g=I+G$, the series $F'\in\Cz{2}$ defined by $\lambda I+F'=g^{-1}\circ(\lambda I+F)\circ g$ satisfies
\begin{enumerate}
\item[(i)] $\ord(F')\ge\min(\Nn^+_\sigma)+1$\footnote{We use the convention $\min\emptyset=+\infty$.};
\item[(ii)] $\|F'\|_{R-7\varepsilon}\le2\|F\|_R$.
\end{enumerate}
\end{proposition}
\begin{proof}
Let $\rho:=R-\varepsilon$ and $\mu:=\|F\|_R$. By \eqref{eq:one-step hyp} and Lemma~\ref{lemma:cauchy}(a),
$$
\mu\le\frac{\sigma\varepsilon}2\le\varepsilon,\qquad\|F\|'_R\le\frac{\|F\|_{R+\varepsilon}}{\varepsilon}\le\frac\sigma2.
$$

We divide the proof in fours steps:
\begin{description}
    \item[Step 1: existence and uniqueness of $G$] 
Consider $\HH(G):=\Lambda_\sigma(F\circ(I+G))$ on the ball $X=\{G\in\A^2_\rho:\|G\|_\rho\le\varepsilon\}$. For $G\in X$ we have $\|I+G\|_\rho\le\rho+\varepsilon=R$. By \eqref{eq:Lambda} and Lemma~\ref{lemma:composition}, $\|\HH(G)\|_\rho\le\sigma^{-1}\mu\le\varepsilon$. By Lemma~\ref{lemma:lagrange}, $$\|\HH(G_1)-\HH(G_2)\|_\rho\le\sigma^{-1}\|F\|'_R\|G_1-G_2\|_\rho\le\frac12\|G_1-G_2\|_\rho.$$ The contraction mapping principle gives a unique fixed point $G\in X$, which satisfies $L_\lambda G=\Pp^-_\sigma(F\circ(I+G))$. 

\item[Step 2: the small divisors part $\tilde{F}$]
Let $$\tilde F:=F\circ(I+G)-L_\lambda G=\Pp^+_\sigma(F\circ(I+G)).$$ Then $\|\tilde F\|_\rho\le \|F\circ(I+G)\|_\rho\le\|F\|_{\rho+\varepsilon}=\mu$, and $\tilde F$ contains only monomials $z^m$ with $m-1\in\Nn^+_\sigma$ and $m\ge2$. 
Hence $\ord(\tilde F)\ge\min(\Nn^+_\sigma)+1$.

\item[Step 3: estimate the inverse of $g=I+G$]
 Since $\rho>3\varepsilon$, Lemma~\ref{lemma:inverse} gives $g^{-1}=I+H$ with $\|H\|_{R-4\varepsilon}\le\varepsilon$.

\item[Step 4: estimate the new remainder $F'$]
 Let $$A:=g\circ R_\lambda=\lambda I+G\circ R_\lambda.$$ Using \eqref{eq:homological},
$$
(\lambda I+F)\circ g=\lambda I+\lambda G+L_\lambda G+\tilde F=A+\tilde F.
$$
Since $(I+H)\circ A=g^{-1}\circ g\circ R_\lambda=\lambda I$, we get $A+H\circ A=\lambda I$, and therefore
\begin{align*}
\lambda I+F'&=(I+H)\circ(A+\tilde F)\\
&=\lambda I+\tilde F+\big[H\circ(A+\tilde F)-H\circ A\big].
\end{align*}
Let $r:=R-7\varepsilon>0$. Because $|\lambda|=1$, $\|G\circ R_\lambda\|_r=\|G\|_r\le\varepsilon$. Hence $\|A\|_r\le r+\varepsilon$ and $\|A+\tilde F\|_r\le r+\varepsilon+\mu\le R-5\varepsilon$. By Lemma~\ref{lemma:lagrange} and Lemma~\ref{lemma:cauchy}(a),
$$
\|H\circ(A+\tilde F)-H\circ A\|_r\le\|H\|'_{R-5\varepsilon}\|\tilde F\|_r\le\frac{\|H\|_{R-4\varepsilon}}{\varepsilon}\,\mu\le\mu.
$$
Hence $\|F'\|_r\le\|\tilde F\|_r+\mu\le2\mu$, which is (ii). By Lemma~\ref{lemma:difference} (with $\phi=H\in\Cz{2}$), the difference $H\circ(A+\tilde F)-H\circ A$ has order $>\ord(\tilde F)$, so $\ord(F')\ge\ord(\tilde F)$, which is (i).
\end{description}
\end{proof}

\section{Arithmetics and the inductive scheme}\label{sec:arithmetic}

\subsection{Continued fractions}

Let $\alpha=[a_0;a_1,a_2,\dots]\in\Rr\setminus\Qq$ have convergents $p_n/q_n$, where $q_{-1}=0$, $q_0=1$ and $q_{n+1}=a_{n+1}q_n+q_{n-1}$. Let $\theta_n:=|q_n\alpha-p_n|$ and let $\dist{x}$ denote the distance from $x$ to $\Zz$. We use the following classical facts (see e.g.\ \cite[Chapter~II]{khinchin}):
\begin{enumerate}
\item \label{prop:cf:1}The reciprocal Fibonacci constant is
$\psi :=\sum_{n\ge 1}F_n^{-1}
=3.35988566\ldots$,
where $F_n$ are the Fibonacci numbers for $n\geq1$. Because $q_n\geq F_n$, we have 
$S(\alpha)=\sum_{n\ge0}q_n^{-1}\le1+\psi<5$.
\item \label{prop:cf:2}$\dfrac1{q_{n+1}+q_n}<\theta_n<\dfrac1{q_{n+1}}$ for $n\ge0$.
\item \label{prop:cf:3}$\dist{q\alpha}\ge\theta_n$ for $n\ge0$ and $1\le q<q_{n+1}$.
\end{enumerate}
Fact \eqref{prop:cf:1} follows immediately from the recursion formula relating the $q_n$'s, fact \eqref{prop:cf:2} follows from the identity $q_{n+1}\theta_n + \theta_{n+1}q_n=1$ and fact \eqref{prop:cf:3} is the best approximation property of the convergents.


The following elementary lemma establishes that, at level $2\theta_{n-1}$, every monomial $z^m$ with $2\le m\le q_n$ is a large divisor.
\begin{lemma}\label{lemma:arithmetic}
Let $\lambda=e^{2\pi i\alpha}$ and $\sigma_n:=2\theta_{n-1}$ for $n\ge1$. Then
$$
\frac1{q_n}<\sigma_n<\frac2{q_n}\le2\qquad\text{and}\qquad\min\big(\Nn^+_{\sigma_n}\big)\ge q_n.
$$
\end{lemma}
\begin{proof}
The lower and upper bound on $\sigma_n$ follow from  \eqref{prop:cf:2} above, using $q_{n-1}\le q_n$. For $1\le q<q_n$, since $|\sin\pi x|\ge2\dist{x}$ and by the best approximation property \eqref{prop:cf:3},
$$
|\lambda^q-1|=2|\sin(\pi q\alpha)|\ge4\dist{q\alpha}\ge4\theta_{n-1}>\sigma_n,
$$
that is $q\in\Nn^-_{\sigma_n}$.
\end{proof}

\subsection{The inductive scheme}

Fix $F\in\Cz{2}$ and $\rho_0>0$ with $\|F\|_{\rho_0}<\infty$. Set
$$
\nu_0:=\max\Big\{1,\frac{\|F\|_{\rho_0}}{\rho_0}\Big\},\qquad\beta:=\log(32e\,\nu_0)=\log(32e)+\log^+\frac{\|F\|_{\rho_0}}{\rho_0},
$$
and define recursively, for $n\ge1$, the following sequences:
\begin{equation}\label{eq:scheme}
\begin{split}
x_n:=\frac{\log q_n+\beta}{q_{n-1}},\qquad\rho_n:=\rho_{n-1}e^{-x_n},\\
\nu_n:=2\,e^{-x_nq_{n-1}+1}\nu_{n-1},\qquad\varepsilon_n:=\frac{\rho_n\nu_n}{\sigma_n},
\end{split}
\end{equation}
where $\sigma_n$ is defined in Lemma~\ref{lemma:arithmetic}. 
Since $e^{x_nq_{n-1}}=q_ne^\beta=32e\,\nu_0q_n$, we have 
\begin{equation}\label{eq:nu explicit}
\nu_n=\frac{\nu_0}{(16\nu_0)^n\,q_1q_2\cdots q_n}.
\end{equation}
Recall that $\alpha$ is a \emph{Brjuno number} if $B(\alpha)=\sum_{n\ge0}q_n^{-1}\log q_{n+1}<\infty$.
\begin{lemma}\label{lemma:bookkeeping}
For every $n\ge1$:
\begin{enumerate}
\item[(a)] $x_n>1/(q_{n-1}+1)$;
\item[(b)] $8(q_{n-1}+1)\,\varepsilon_n\le\rho_n$;
\item[(c)] $\rho_n+8\varepsilon_n<\rho_{n-1}$.
\end{enumerate}
Moreover $\rho_\infty:=\lim_n\rho_n=\rho_0\,e^{-B(\alpha)-\beta S(\alpha)}$, which is positive if $\alpha$ is a Brjuno number.
\end{lemma}
\begin{proof}
Inequality (a) holds because $\beta\ge\log(32e)>1$, so $x_n\ge\beta/q_{n-1}>1/q_{n-1}$. Next, (b) is equivalent to $8(q_{n-1}+1)\nu_n\le\sigma_n$. Since $\sigma_n>1/q_n$ (Lemma~\ref{lemma:arithmetic}), it suffices to show that $8(q_{n-1}+1)q_n\nu_n\le1$. By \eqref{eq:nu explicit}, $q_n\nu_n=\nu_0(16\nu_0)^{-n}(q_1\cdots q_{n-1})^{-1}$. For $n=1$ we get $8\cdot2\cdot\nu_0/(16\nu_0)=1$. For $n\ge2$ we use $q_{n-1}+1\le2q_{n-1}\le2q_1\cdots q_{n-1}$ and obtain $8(q_{n-1}+1)q_n\nu_n\le16\nu_0(16\nu_0)^{-n}=1/(16\nu_0)^{n-1}\le1$ because $\nu_0\ge 1$. This shows inequality (b).
Inequality (c) follows from (a) and (b). Indeed, $\rho_n+8\varepsilon_n\le\rho_n\big(1+\frac1{q_{n-1}+1}\big)<\rho_ne^{1/(q_{n-1}+1)}<\rho_ne^{x_n}=\rho_{n-1}$.

Finally, $\sum_{n\ge1}x_n=\sum_{n\ge1}\frac{\log q_n}{q_{n-1}}+\beta\sum_{n\ge1}\frac1{q_{n-1}}=B(\alpha)+\beta S(\alpha)$.
\end{proof}


\begin{proposition}\label{prop:induction}
Let $\lambda=e^{2\pi i\alpha}$ with $\alpha\in\Rr\setminus\Qq$, $f=\lambda I+F$ with $F\in\Cz{2}$ and $\|F\|_{\rho_0}<\infty$ for some $\rho_0>0$, and let the numbers \eqref{eq:scheme} be as above. Then there are $G_1,G_2,\ldots\in\Cz{2}$ and $F^{(0)}=F,F^{(1)},F^{(2)},\ldots\in\Cz{2}$ such that, with $g_n=I+G_n$, $h_0:=I$ and $h_n:=g_1\circ\cdots\circ g_n$, for every $n\ge0$:
\begin{enumerate}
\item[(i)] $h_n^{-1}\circ f\circ h_n=\lambda I+F^{(n)}$;
\item[(ii)] $\ord(F^{(n)})\ge q_n+1$ and $\|F^{(n)}\|_{\rho_n}\le\nu_n\rho_n$;
\item[(iii)] $\|G_n\|_{\rho_n}\le\varepsilon_n$ for $n\ge1$.
\end{enumerate}
\end{proposition}
\begin{proof}
We prove this proposition employing induction on $\mathbb N$. For $n=0$ we have $\ord(F^{(0)})\ge2=q_0+1$ and $\|F^{(0)}\|_{\rho_0}\le\nu_0\rho_0$. Assume that $F^{(n-1)}$ has been constructed, with $\ord(F^{(n-1)})\ge N:=q_{n-1}+1$ and $\|F^{(n-1)}\|_{\rho_{n-1}}\le\nu_{n-1}\rho_{n-1}$. We apply Proposition~\ref{prop:one-step} to $F^{(n-1)}$, with $\sigma=\sigma_n\le2$, $\varepsilon=\varepsilon_n>0$ and $R=\rho_n+7\varepsilon_n>7\varepsilon_n$. To check \eqref{eq:one-step hyp}, notice that $R+\varepsilon_n=\rho_n+8\varepsilon_n<\rho_{n-1}$ by Lemma~\ref{lemma:bookkeeping}(c). Lemma~\ref{lemma:cauchy}(b), Lemma~\ref{lemma:bookkeeping}(b) and the inequality $(1+1/N)^N\le e$ then give
\begin{align*}
\|F^{(n-1)}\|_{\rho_n+8\varepsilon_n}&\le\Big(\frac{\rho_n}{\rho_{n-1}}\Big)^N\Big(1+\frac{8\varepsilon_n}{\rho_n}\Big)^N\nu_{n-1}\rho_{n-1}\le  e^{-x_nN+1}\nu_{n-1}\rho_{n-1}\\
&=e^{-x_nq_{n-1}+1}\nu_{n-1}\rho_n=\frac{\nu_n\rho_n}{2}=\frac{\sigma_n\varepsilon_n}{2}.
\end{align*}
Proposition~\ref{prop:one-step} therefore gives $G_n$ with $\|G_n\|_{\rho_n}\le\|G_n\|_{R-\varepsilon_n}\le\varepsilon_n$, and $F^{(n)}:=F'$ with $\lambda I+F^{(n)}=g_n^{-1}\circ(\lambda I+F^{(n-1)})\circ g_n=h_n^{-1}\circ f\circ h_n$. Moreover
$$
\|F^{(n)}\|_{\rho_n}\le2\|F^{(n-1)}\|_{R}\le2\|F^{(n-1)}\|_{\rho_n+8\varepsilon_n}\le\nu_n\rho_n,
$$
and, by Lemma~\ref{lemma:arithmetic}, $\ord(F^{(n)})\ge\min(\Nn^+_{\sigma_n})+1\ge q_n+1$.
\end{proof}

\section{Convergence and proof of Theorem~\ref{thm:main}}\label{sec:convergence}

Recall from Lemma~\ref{lemma:bookkeeping} that $\rho_\infty=\lim_n\rho_n$. 
\begin{lemma}\label{lemma:convergence}
Under the hypothesis of Proposition~\ref{prop:induction}, we further assume that $\rho_\infty>0$. Then $h_n$ converges in $\A_s$ to $h=I+H$ with $H\in\Cz{2}$ where $s:=\rho_\infty/2$.
\end{lemma}
\begin{proof}
First, $\|h_n\|_{\rho_n}\le\rho_0$ for all $n\ge0$. This holds for $h_0=I$. Since $\|g_n\|_{\rho_n}\le\rho_n+\varepsilon_n<\rho_{n-1}$ (Lemma~\ref{lemma:bookkeeping}(c)), Lemma~\ref{lemma:composition} gives $\|h_n\|_{\rho_n}=\|h_{n-1}\circ g_n\|_{\rho_n}\le\|h_{n-1}\|_{\rho_{n-1}}$.

Next, $h_n-h_{n-1}=h_{n-1}\circ g_n-h_{n-1}\circ I$, where $\|g_n\|_s\le s+\varepsilon_n$ and $\|I\|_s=s$. Moreover $\rho_{n-1}-\varepsilon_n>\rho_n\ge\rho_\infty$, so $\rho_{n-1}-(s+\varepsilon_n)\ge\rho_\infty/2$. Lemmas~\ref{lemma:lagrange} and~\ref{lemma:cauchy}(a) give
$$
\|h_n-h_{n-1}\|_s\le\|h_{n-1}\|'_{s+\varepsilon_n}\|G_n\|_s\le\frac{\|h_{n-1}\|_{\rho_{n-1}}}{\rho_\infty/2}\,\varepsilon_n\le\frac{2\rho_0}{\rho_\infty}\,\varepsilon_n.
$$
By Lemma~\ref{lemma:bookkeeping}(c), $\sum_n\varepsilon_n\le\frac18\sum_n(\rho_{n-1}-\rho_n)<\rho_0$. Hence $(h_n)$ is a Cauchy sequence in the Banach space $\A_s$. 
\end{proof}

\begin{proof}[Proof of Theorem~\ref{thm:main}]
Let $w$ be the normalization of $M$ (Lemma~\ref{lemma:normalization}); only (M2) is used. Since $F\in\CM(M)=\bigcup_\rho\A_\rho$, we can fix $\rho_0$ with $\|F\|_{\rho_0}<\infty$. We construct the inductive scheme with the numbers \eqref{eq:scheme} and obtain the sequence $(h_n)_{n\ge0}$ of Proposition~\ref{prop:induction}. Since $\alpha$ is a Brjuno number, Lemma~\ref{lemma:bookkeeping} gives $\rho_\infty=\rho_0e^{-B(\alpha)-\beta S(\alpha)}>0$. By Lemma~\ref{lemma:convergence}, $h_n\to h$ in $\A_{\rho}$, where $\rho:=\rho_\infty/2$.

We show that $h$ solves \eqref{eq:linearization}. By Proposition~\ref{prop:induction}(i), $f\circ h_n=h_n\circ(\lambda I+F^{(n)})$. By Lemma~\ref{lemma:difference} and Proposition~\ref{prop:induction}(ii),
$$
\ord\big(f\circ h_n-h_n\circ R_\lambda\big)=\ord\big(h_n\circ(\lambda I+F^{(n)})-h_n\circ(\lambda I)\big)\ge q_n+1.
$$
Thus $f\circ h=h\circ R_\lambda$, and by Lemma~\ref{thm:formal}, $h$ is the unique formal linearization. We have shown that $\|h\|_{\rho}<\infty$, so $h\in\CM(M)$. Finally $h^{-1}\in\CM(M)$ by Proposition~\ref{prop:closure}(c).
\end{proof}

\section*{Declaration on the use of AI tools}

The authors used AI-assisted tools to improve the readability of the manuscript, including language editing, the refinement of mathematical exposition, and the simplification of some proofs. The authors take full responsibility for the mathematical content, arguments, and conclusions of the paper.

\end{document}